\documentclass[12pt,leqno]{amsart}
\usepackage[a4paper,margin=28mm]{geometry}
\usepackage[T1]{fontenc}
\usepackage{lmodern}
\usepackage{amsmath,amssymb,amsthm}
\usepackage{booktabs,array,enumitem,microtype}
\usepackage[hidelinks]{hyperref}

\hypersetup{
  pdftitle={A complete sevenfold without elementary contractions},
  pdfauthor={Osamu Fujino and Hiroshi Sato}
}

\newtheorem{theorem}{Theorem}[section]
\newtheorem{proposition}[theorem]{Proposition}
\newtheorem{lemma}[theorem]{Lemma}
\newtheorem{corollary}[theorem]{Corollary}
\theoremstyle{definition}

\newtheorem{remark}[theorem]{Remark}
\newtheorem{question}[theorem]{Question}
\numberwithin{equation}{section}
\newcommand{\Q}{\mathbb Q}
\newcommand{\R}{\mathbb R}
\newcommand{\Z}{\mathbb Z}
\newcommand{\OO}{\mathcal O}
\newcommand{\cT}{\mathcal T}
\newcommand{\cone}{\operatorname{Cone}}

\setlist[enumerate]{label=\textup{(\roman*)},leftmargin=*}
\title[A sevenfold without elementary contractions]{A complete sevenfold without elementary contractions}
\author[Osamu Fujino]{Osamu Fujino}
\author[Hiroshi Sato]{Hiroshi Sato}
\address{Department of
Mathematics, Graduate School of Science,
Kyoto University, Kyoto 606-8502, Japan}
\email{fujino@math.kyoto-u.ac.jp}
\address{Department of Applied Mathematics,
Faculty of Science, Fukuoka University,
8-19-1, Nanakuma, Jonan-ku, Fukuoka 814-0180, Japan}
\email{hirosato@fukuoka-u.ac.jp}

\subjclass[2020]{Primary 14E30, 14M25; Secondary 52B20, 52C35}
\keywords{Complete toric variety, nonprojective toric variety, elementary contraction, primitive relation, staircase triangulation}

\date{2026/12/21, version 0.19}

\begin{document}

\begin{abstract}
We construct a complete $\Q$-factorial toric sevenfold of Picard
number $318$ with no elementary contraction, by completing the fan
associated with a flip-free triangulation of Santos.
Taking products with projective spaces yields counterexamples
to the
Fujino--Sato projectivization conjecture in every dimension at least seven.
In an appendix,
we show that every contraction from a complete complex toric variety
in the analytic category is the analytification of a toric contraction.
In particular, the complex sevenfold admits no analytic elementary
contraction.
\end{abstract}

\maketitle

\section{Introduction}

This is the second paper in a series on the interplay between
discrete geometry and toric birational geometry.
In \cite{FujinoSatoThreefold}, we proved the Fujino--Sato
projectivization conjecture in dimension three.
Here we use a construction from discrete geometry to disprove
the conjecture in dimension seven.
In \cite{FujinoSatoFivefold}, we proceed in the opposite direction,
using toric Mori theory to construct a disconnected flip graph
for $31$ points in $\R^4$.

Santos constructed a triangulation of $324$ points in $\R^6$
with no geometric flips and remarked that his construction
``is likely to have an impact in algebraic geometry too''
\cite[p.~611]{Santos2000}.
We use his triangulation to prove the following theorem.

\begin{theorem}\label{thm:main}
There is a complete $\Q$-factorial toric sevenfold $X$ of Picard number
$318$ admitting no elementary contraction, whether small,
divisorial, or of fiber type. In particular, $X$ admits no nontrivial
projective contraction.
\end{theorem}

In the algebraic part of the paper, we work over an algebraically
closed field. Here a \emph{contraction} is a proper surjective morphism
$f\colon X\to Y$ of normal varieties with $f_*\OO_X=\OO_Y$. We note
that if $X$ is toric, then $f\colon X\to Y$ automatically becomes a
toric contraction morphism for a suitable toric structure on $Y$ (see
Theorem~\ref{thm-tanaka}). It is \emph{elementary} if $\rho(X/Y)=1$,
where $\rho(X/Y)=\dim N^1(X/Y)$ is the relative Picard number.
Projectivity is not part of this definition.

In toric Mori theory, a projective morphism allows one to contract
relative extremal rays and to run the minimal model program over the
base \cite{FujinoSatoMori}. Theorem~\ref{thm:main} shows that
completeness alone does not guarantee even a first elementary step,
regardless of the sign of the canonical divisor; note that this does
not exclude proper contractions of higher relative Picard number.
Moreover, the sevenfold $X$ is nonprojective but has a projective
$\Q$-factorial toric model isomorphic to it in codimension one
\cite[Theorem~1.3]{FujinoSatoProjectivity}. It cannot reach such a
model by a sequence of flips, flops, and anti-flips in the sense of
\cite[Definition~2.2]{FujinoSatoProjectivity}, since any first step
would require a small projective toric contraction of relative Picard
number one. This gives a counterexample to the Fujino--Sato
projectivization conjecture
\cite[Conjecture~1.4]{FujinoSatoProjectivity}.
In particular, the small $\Q$-factorial modification described in
\cite[Section~2.1 and Theorem~3.1]{Rossi26} cannot in general
be realized as a $D$-flip in the sense of
\cite[Definition~2.2]{FujinoSatoProjectivity}.

Taking products with projective spaces yields the following consequence
of Theorem~\ref{thm:main}. The proof is given in
Section~\ref{sec:final}.

\begin{corollary}\label{cor:higher-dimensional-counterexamples}
For every integer $d\geq 7$, there exists a nonprojective complete
$\Q$-factorial toric variety of dimension $d$ which admits no
elementary birational contraction. In particular, the Fujino--Sato
projectivization conjecture
\cite[Conjecture~1.4]{FujinoSatoProjectivity}
fails in every dimension at least seven.
\end{corollary}

We also consider the complex analytic setting.

\begin{corollary}\label{cor:analytic}
Let $X$ be the complete $\Q$-factorial toric sevenfold of
Theorem~\ref{thm:main}, defined over $\mathbb{C}$. Then its
analytification $X^{\mathrm{an}}$ is a compact non-K\"ahler normal
complex analytic space admitting no elementary contraction in the
category of normal complex analytic spaces.
\end{corollary}

The proof is given in Appendix~\ref{app:algebraicity}. Indeed, $X^{\mathrm{an}}$ is a nonprojective compact normal Moishezon
space, and $X$ has $\Q$-factorial kawamata log terminal singularities
(see, for example, \cite{fujino-foundations}), and in particular only
rational singularities; thus $X^{\mathrm{an}}$ is not K\"ahler by
\cite[Theorem~1.6]{namikawa}. Moreover, in
Appendix~\ref{app:algebraicity}, we show that every analytic
contraction from a complete complex toric variety is the
analytification of a toric contraction (Theorem~\ref{thm-algebraic}).
Thus, even allowing arbitrary normal complex analytic spaces as
targets, $X^{\mathrm{an}}$ admits no analytic elementary contraction.
These results illustrate why one cannot extend the cone and contraction
theorem directly without assuming projectivity or the K\"ahler
condition.

Although the sevenfold has Picard number $318$, the proof of
Theorem~\ref{thm:main} does not require computer calculations. The main
point is to rule out contractions associated with the ray added to
complete the fan. Symmetries of the fan and a barycentric-coordinate
formula for staircase triangulations reduce the birational case to four
representative staircase cases. The final cone extension tests can then
be checked by hand. The computer verification in
Section~\ref{sec:final} is an independent check and is not used in the
proof.

Santos's proof that his triangulation admits no geometric flip also
does not rely on computer calculations. J\"org Rambau independently
used TOPCOM to verify that the specified simplices triangulate the
integer point configuration and that this triangulation has no flips
\cite[Theorem~1, \S3.4, and Acknowledgements]{Santos2000}.

\medskip

We conclude this introduction with four natural questions arising
from Theorem~\ref{thm:main}. In the following discussion, we consider
only varieties of positive dimension.
Every projective $\Q$-factorial toric variety admits an elementary
contraction by \cite[Theorems~4.1 and~4.5]{FujinoSatoMori}.
The same holds for every complete nonprojective $\Q$-factorial
toric threefold by \cite[Theorem~1.1]{FujinoSatoThreefold}.
Indeed, the first step of a sequence of flips, flops, and anti-flips
leading to a projective model requires a small elementary contraction.
Since complete toric curves and surfaces are projective, the minimum
dimension in Question~\ref{q:dimension} lies between four and seven.

\begin{question}\label{q:dimension}
What is the smallest dimension in which there exists a complete
$\Q$-factorial toric variety admitting no elementary contraction?
In particular, does such a variety exist in dimension four, five,
or six?
\end{question}

Every complete $\Q$-factorial toric variety of Picard number at most
two is projective (see \cite[Remark~1.6]{FujinoSatoProjectivity}).
Thus the minimum Picard number in Question~\ref{q:picard} lies
between $3$ and $318$.

\begin{question}\label{q:picard}
What is the smallest Picard number of a complete $\Q$-factorial
toric variety admitting no elementary contraction?
In particular, does there exist such a variety of Picard number
less than $318$?
\end{question}

\begin{question}\label{q:smooth}
Does there exist a smooth complete toric variety admitting no
elementary contraction?
\end{question}

The smooth toric fivefold constructed in
\cite[Theorem~1.2]{FujinoSatoFivefold} is a counterexample to the
Fujino--Sato projectivization conjecture, but it admits $18$
elementary contractions, all of which are flopping contractions.
Thus it does not settle Question~\ref{q:smooth}.
From the viewpoint of the minimal model program, it is also
natural to drop the toric assumption while retaining the
nonprojectivity assumption.

\begin{question}\label{q:general}
Let $X$ be a complete nonprojective $\Q$-factorial algebraic
variety with kawamata log terminal singularities.
Suppose that $X$ admits no elementary contraction.
What is the smallest possible dimension of $X$?
What is the smallest possible Picard number of $X$?
Can $X$ be smooth?
\end{question}

\subsection*{AI disclosure}
The authors used ChatGPT (OpenAI) to help develop mathematical
arguments, identify relevant references, and draft and revise
the manuscript. They also used it to write code to check
the construction of the fan and the contractibility of
its wall relations.

The authors take full responsibility for the correctness,
originality, and integrity of this work.

\subsection*{Acknowledgments}
The first author was partially supported by JSPS KAKENHI Grant Number JP23K20787. The second author was partially supported by JSPS KAKENHI Grant Number JP24K06679.

\section{Wall relations and the cone extension criterion}

Let $\Sigma$ be a complete simplicial $n$-dimensional fan,
and let $X=X_\Sigma$ be its toric variety. We identify
each ray with its primitive generator. A set of rays \emph{spans a cone
of $\Sigma$} if it is the ray set of such a cone.
The empty set spans the zero cone.
A \emph{primitive collection} is
a set of rays that does not span a cone,
although every proper subset does.

A wall $\omega$ is a cone of dimension $n-1$. The two maximal cones
containing it have $n+1$ rays in their union. These rays have a unique
linear relation up to scalar. We orient it so that the coefficients of
the two rays outside $\omega$ are positive, and write it, omitting zero
coefficients, as
\begin{equation}\label{eq:wall}
 \sum_{p\in P}\alpha_p p=\sum_{m\in M}\beta_m m,
 \qquad \alpha_p,\beta_m>0.
\end{equation}
$M$ can be empty, that is, the right side can be zero. The oriented coefficient vector represents
the numerical class of the invariant wall curve up to positive
scaling. Thus, we obtain the numerical ray
$R_{\omega}=\mathbb{R}_{\ge 0}[V(\omega)]\subset N_1(X)_\mathbb{R}$.
Indeed, rational values on the rays of a simplicial fan define
a rational piecewise linear function, and the degree on a wall curve
is a positive multiple of the bend across the wall
\cite[\S6.4]{CLS11}. In particular, the signs of the wall relation
are intrinsic. Its negative support $M$ is contained in $\omega$.

\begin{remark}\label{lem:projective}
Although projectivity is not part of the definition, every elementary
contraction $f\colon X\to Y$ from a complete $\Q$-factorial toric variety
is projective. Moreover, the numerical classes of the invariant curves
contracted by $f$ lie on a single ray in $N_1(X)_{\mathbb R}$.
The locus in $Y$ over which the fibers of $f$ have positive
dimension is nonempty, closed, and torus invariant.
It therefore contains a torus fixed point, and the fiber
over this point contains an invariant curve.
Since $\rho(X/Y)=1$, the numerical classes of all invariant
curves contracted by $f$ are proportional.
They cannot lie on opposite rays. Otherwise, their oriented wall
relations would be negative multiples of one another. Since the rays
with negative coefficients in a wall relation span a cone of the fan,
both sides of the resulting relation would span cones. If both sides
are nonempty, their common positive sum belongs to the relative
interiors of two distinct cones, which is impossible. If one side is
empty, reversing the relation would make all nonzero coefficients
negative, contrary to the orientation of a wall relation.
Thus a Cartier divisor having positive degree on one contracted
invariant curve has positive degree on all of them. Such a divisor
exists by the definition of numerical equivalence, since a wall
curve has nonzero numerical class. The relative toric ampleness
criterion then shows that $f$ is projective \cite[Theorem~7.2.12]{CLS11}.
\end{remark}

\begin{proposition}[Cone extension criterion]\label{prop:criterion}
For an oriented wall relation \eqref{eq:wall}, the following are
equivalent.
\begin{enumerate}
\item The numerical ray $R_\omega$ of the relation is contractible,
that is,
there is a toric contraction whose contracted curves are exactly
the curves with numerical class on this ray.
\item For every set of rays $L$ disjoint from $P\cup M$ such that
$M\cup L$ spans a cone of $\Sigma$, the set
\begin{equation}\label{eq:extension}
 M\cup(P\setminus\{p\})\cup L
\end{equation}
spans a cone of $\Sigma$ for every $p\in P$.
\end{enumerate}
When these conditions hold, $P$ is a primitive collection.
The wall relation \eqref{eq:wall} is recovered from the primitive
relation of $P$ by cancelling common terms and rescaling by a
positive factor.
\end{proposition}

\begin{proof}
For smooth equivariant blow-downs, the cone extension condition and
its reformulation in terms of primitive collections appear in
\cite[Theorem~4.10\textup{(2)--(3)}]{Sato00}.
Casagrande extended the criterion to contractible classes on smooth
complete toric varieties
\cite[Theorem~2.2 and Proposition~3.4]{Casagrande03}.
For the complete $\Q$-factorial case we use
\cite[Th\'eor\`eme~2.4.6]{Guilbot12}.
If necessary, we take the Stein factorization,
which does not change the contracted curves.
The necessity of the cone
extension condition for relative extremal contractions is also given in
\cite[Proposition~2.4 and Theorem~3.4]{Sato05}.
The weights on the positive side need not be equal in the simplicial case.

Here is why no separate primitivity test is necessary in (ii) for a
\emph{wall} relation. The set $M$ spans a cone, so $L=\varnothing$
shows that every proper subset of $P$ spans a cone. If $M$ is nonempty,
the equality of positive combinations prevents $P$ from spanning a
cone, by the disjointness of relative interiors of cones of the fan.
If $M$ is empty, the positive dependence prevents $P$ from spanning a
strongly convex cone. Thus $P$ is primitive. To identify the
wall relation with the primitive relation written using the
unweighted sum, put $t=\min_{p\in P}1/\alpha_p$ and write
\[
 \sum_{p\in P}p=\sum_{p\in P}(1-t\alpha_p)p+
                         \sum_{m\in M}t\beta_m m .
\]
The nonzero terms give a positive expression in the rays of a face of
\eqref{eq:extension} with $L=\varnothing$. Removing the terms common
to both sides of the resulting primitive relation recovers
\eqref{eq:wall} up to scale. This is the relation to which the
simplicial version of the criterion applies.
\end{proof}

A contractible wall class gives an elementary contraction, since
its contracted curves span one numerical line. Conversely,
by Remark
\ref{lem:projective} an elementary contraction is projective, and its
relative ray is generated by a wall curve
\cite[Theorem~4.1 and Remark~4.2]{FujinoSatoMori}.
Sato's relative theorem then gives \eqref{eq:extension} for its wall
relation, whether or not the target is projective.
For such a contraction, $M=\varnothing$ is the fiber-type case, and
$M\ne\varnothing$ is the birational case
\cite[Theorem~3.4 and \S\S3.5--3.6]{Sato05}.

\begin{corollary}\label{cor:maximal}
Let $P$ and $M$ be the supports of an oriented wall relation
satisfying Proposition~\ref{prop:criterion}\textup{(ii)}.
Every maximal
cone containing $M$ contains all but one ray of $P$.
\end{corollary}
\begin{proof}
Let $\sigma$ be a maximal cone containing $M$, and take
$L=\sigma(1)\setminus(P\cup M)$. Its subset $M\cup L$ spans a
cone by simpliciality. If $\sigma$ contained fewer than $|P|-1$
rays of $P$, \eqref{eq:extension} would give a simplicial cone
with more than $n$ rays. It cannot contain all of $P$, since $P$
is primitive.
\end{proof}

\section{Staircase triangulations}\label{sec:stairs}

Let $B=[B_0,\ldots,B_r]\subset\mathbb{R}^r$ and $Z=[Z_0,\ldots,Z_s]\subset\mathbb{R}^s$ be an
$r$-simplex and an $s$-simplex, respectively,
each with an ordering of its vertices. A \emph{staircase} is a path from $(0,0)$
to $(r,s)$ in the index grid, using horizontal steps $H=(1,0)$
and vertical steps $V=(0,1)$. For a path $\gamma$,
let $S_\gamma\subset\mathbb{R}^{r+s}$
be the $(r+s)$-simplex with vertices $(B_i,Z_j)$ for the nodes $(i,j)$
of $\gamma$.
These simplices form the \emph{staircase triangulation}
of $B\times Z\subset\mathbb{R}^{r+s}$
\cite[Section~2.2, p.~620]{Santos2000}.

\begin{lemma}[Barycentric coordinates along a staircase]\label{lem:prefix}
For $(x,z)\in\mathbb{R}^r\times\mathbb{R}^s$,
let $(c_i)_{i=0}^{r}$ and $(d_j)_{j=0}^{s}$ be the barycentric
coordinates of $x$ and $z$ with respect to the vertices of $B$ and $Z$,
respectively. Thus
\[
  x=\sum_{i=0}^{r}c_iB_i,\quad \sum_{i=0}^{r}c_i=1,
  \qquad
  z=\sum_{j=0}^{s}d_jZ_j,\quad \sum_{j=0}^{s}d_j=1.
\]
The coefficients are uniquely determined and may be negative. For $0\le i\le r$ and $0\le j\le s$, set
$C_i=\sum_{k=0}^{i}c_k$ and $D_j=\sum_{k=0}^{j}d_k$.
Read the path from its start. Assign to an
$H$ leaving column $i$ the number $C_i$, and to a $V$ leaving row $j$
the number $D_j$. Prepend $0$ and append $1$ to this list.
The barycentric coordinates of $(x,z)$ in $S_\gamma$, in
path order, are the consecutive differences (later minus earlier).
In particular, at the node $(i,j)$, an $HV$ corner has coefficient
$D_j-C_{i-1}$ and a $VH$ corner has coefficient $C_i-D_{j-1}$.
\end{lemma}
\begin{proof}
Let $\lambda_k$ be the barycentric coordinate of $(x,z)$
corresponding to the $k$-th vertex of the path simplex.
Place $\lambda_k$ at that vertex of the grid
and put zero at every grid point off the path.
Projecting to the first factor shows that the
entries in column $i$ sum to $c_i$,
while projecting to the second factor shows that the entries in row $j$ sum to $d_j$. Just before an $H$ leaving column $i$, the path has visited
exactly its nodes in columns $0,\ldots,i$, since it cannot return
to any of these columns after that step. Its total up to then is
$C_i$. The corresponding total before a $V$ leaving row $j$ is
$D_j$. Consecutive totals differ by the weight at the intervening node.
The proof uses no nonnegativity assumption.
\end{proof}

\begin{lemma}[Facets inside a product cell]\label{lem:corners}
Deleting a turning node from a staircase gives the common facet
with the staircase obtained by interchanging the two steps
$HV\leftrightarrow VH$ at that node.
In particular,
the common facet is not contained in the boundary of $B\times Z$.
\end{lemma}
\begin{proof}
The two paths have the same vertices except for the two possible
turning nodes of one grid square. Thus the other nodes give the
common facet. The projections retain every vertex of each factor,
so the facet is not in the boundary of the product. At a node
between two horizontal steps, deletion instead removes an entire
column, and between two vertical steps it removes an entire row.
Deleting an endpoint also removes an entire column or row, according
to the direction of the first or last step. These faces are on the
boundary of the product cell.
\end{proof}

A facet on the boundary of a product cell need not be on the boundary
of the full point configuration. We will use this distinction for
type~9 below.

\section{Santos's configuration and the complete fan}

We recall the data of Santos's construction
\cite[Corollary~2.7, Table~7 and \S3.4]{Santos2000}.
We use his result that the ordered simplices give the stated
six-dimensional triangulation and that it admits no geometric flip.

We use the integer coordinates of Santos after reflecting
each of the two coordinate planes in its first axis.
Take subscripts modulo eight and put
\[
 (e_0,\ldots,e_7)=
 ((4,4),(6,0),(4,-4),(0,-6),(-4,-4),(-6,0),(-4,4),(0,6)).
\]
The $81$ points of the first factor in $\Z^4=\Z^2\times\Z^2$ are
\[
\begin{gathered}
 o=0,\qquad h_i=(e_i,0),\qquad v_j=(0,e_{j+1}),\\
 t_{ij}=h_i+v_j\quad(i+j\text{ odd}),\qquad
 s_{ij}=\tfrac12(t_{i+1,j}+t_{i,j+1})\quad(i+j\text{ even}).
\end{gathered}
\]
The notation $s_{ij}$ abbreviates Santos's $s_{i+1/2,j+1/2}$.
For each $(i,j)$ with $i+j$ even, the ordered simplices
are listed below.
\begin{center}
\begin{tabular}{cl@{\qquad}cl}
\toprule
Type & Ordered vertices & Type & Ordered vertices\\
\midrule
1 & $o,s_{i-1,j-1},v_{j+1},t_{i,j+1},s_{ij}$ & 6 & $o,v_j,t_{i-1,j},s_{i-1,j-1},v_{j+1}$\\
2 & $o,s_{i-1,j-1},t_{i+1,j},v_{j+1},s_{ij}$ & 7 & $v_j,t_{i-1,j},s_{i-1,j-1},t_{i+1,j},v_{j+1}$\\
3 & $o,t_{i+1,j},v_{j+1},s_{ij},t_{i+2,j+1}$ & 8 & $t_{i-1,j},s_{i-1,j-1},t_{i+1,j},v_{j+1},s_{ij}$\\
4 & $o,t_{i-1,j},s_{i-1,j-1},v_{j+1},t_{i,j+1}$ & 9 & $t_{i-1,j},s_{i-1,j-1},v_{j+1},t_{i,j+1},s_{ij}$\\
5 & $o,v_j,s_{i-1,j-1},t_{i+1,j},v_{j+1}$ &  & \\
\bottomrule
\end{tabular}
\end{center}
Also include the formal transposes of these lists: interchange
$h_i$ with $v_i$, replace $t_{ij},s_{ij}$ by $t_{ji},s_{ji}$,
and fix $o$. There are $32(9+9)=576$ maximal $4$-simplices.
Write $Q_4$ for the convex hull of the $81$ points, which is the
union of these simplices.

The second factor consists of
\[
 z_0=(0,0),\qquad z_1=(1,0),\qquad z_2=(0,1),\qquad z_3=(-1,-1).
\]
It triangulates the outer triangle $\Delta=[z_1,z_2,z_3]$ into the
three ordered triangles $(z_0,z_1,z_2)$, $(z_0,z_2,z_3)$,
$(z_0,z_3,z_1)$. In each product of an ordered $4$-simplex and an
ordered small triangle take the staircase triangulation. There are
$\binom{6}{2}=15$ staircases per product.
The resulting triangulation $\cT$ of $K=Q_4\times\Delta$ uses all
$324$ points and admits no geometric flip, including flips that change
the induced triangulation of $\partial K$ and flips that delete a point
from the triangulation
\cite[Theorems~1 and 3.3, \S3.4, and Definitions~1.1 and 1.3]{Santos2000}.

For later checks, independent quarter turns in the two coordinate
planes shift $i$ and $j$ by $2$. Exchanging the two planes sends
$h_i$ to $v_{i-1}$ and $v_j$ to $h_{j+1}$, taking a listed simplex
to the formal transpose of a shifted listed simplex with the same
vertex order. This reduces the first-factor calculations to the
untransposed representatives with $(i,j)=(0,0)$ and
$(i,j)=(1,1)$. The cyclic
permutation of $z_1,z_2,z_3$ preserves the second-factor orders.
We keep the labels $z_0,z_1,z_2,z_3$ fixed in the actual cone
comparisons below.

The point $o_K=(o,z_0)$ is in the interior of $K$: the first factor
is centrally symmetric and full dimensional, and $z_0$ is interior
to $\Delta$. For a vertex $u$ of $\cT$ put $\widehat u=(u,1)$
and set $a=(0,\ldots,0,-1)=-\widehat {o_K}$. Define $\Sigma$ by the
following maximal cones:
\begin{align*}
 &\cone\{\widehat u\,|\,u\in S\} &&\text{for a maximal simplex $S$ of $\cT$},\\
 &\cone\left(\{a\}\cup\{\widehat u\,|\,u\in F\}\right)
                    &&\text{for a boundary $5$-simplex $F$ of $\cT$}.
\end{align*}
These are respectively the upper and lower cones. Indeed, the
pyramid with apex $a$ and base $K\times\{1\}$ contains the origin in
its interior. Triangulate its base by $\cT$ and its other facets by
joining $a$ to the boundary triangulation. Coning the resulting
simplices from the origin gives a complete rational simplicial fan.
All $325$ rays are distinct and primitive, because the last
coordinate is $1$ or $-1$. The Picard number of $X_\Sigma$ is
$325-7=318$.

\section{Reduction to boundary faces}\label{sec:reduce}
Suppose that an oriented wall relation \eqref{eq:wall} is
contractible. First suppose that $a$ does not occur.
Every cone of $\Sigma$ not containing $a$ is a cone over
a simplex of $\cT$.
By uniqueness of the wall relation up to scale, its support
is minimally linearly dependent.
Since all rays in the support have height one, the corresponding
vertices of $\cT$ form a circuit.
By \eqref{eq:extension} with $L=\varnothing$, the
simplices on $M\cup(P\setminus\{p\})$, for $p\in P$, all occur in
$\cT$. If one of these simplices can be extended by a set $L$ of
vertices outside $P\cup M$, then its face on $M\cup L$ also occurs,
and \eqref{eq:extension} gives the same extension for every $p\in P$.
Santos's criterion therefore gives a geometric flip of $\cT$
\cite[Definition~1.3]{Santos2000}, a contradiction.

Now suppose $a$ occurs. If $a$ had a negative coefficient, the common
value of the two sides of \eqref{eq:wall} would lie in the relative
interior of the cone spanned by $M$, which contains $a$. The positive
side uses only upper rays, so this value lies in the support of the
upper fan, namely the convex cone over $K\times\{1\}$. But any upper
cone meets the cone spanned by $M$ in a face not containing $a$, and
hence cannot meet its relative interior. Therefore $a$ has a positive
coefficient.

Choose a maximal cone $\sigma$ containing $M$ and set
$L=\sigma(1)\setminus(P\cup M)$. By Corollary~\ref{cor:maximal},
the cones on \eqref{eq:extension} are all maximal, and the cone
for $p=a$ is upper.
Let $S$ be the simplex of $\cT$ whose
lifted vertices generate this cone. For each vertex $u$ of $S$, let
$\lambda_u$ be the barycentric coordinate of $o_K\in\R^6$ with respect
to $u$. The sums in \eqref{eq:lift} are over the vertices of $S$.
Since $a=-\widehat{o_K}$, the wall relation, normalized so that
the coefficient of $a$ is $1$, is
\begin{equation}\label{eq:lift}
 a+\sum_{u\in S}\lambda_u\widehat u=0,\qquad
 \sum_{u\in S}\lambda_u=1,\qquad \sum_{u\in S}\lambda_u u=o_K.
\end{equation}
For each $u$ with $\lambda_u>0$, the cone in
\eqref{eq:extension} for $p=\widehat u$ replaces $\widehat u$
by $a$. Thus the following condition is necessary:
\begin{equation}\label{eq:boundary}
 \lambda_u>0 \quad\Longrightarrow\quad
 \text{the facet of $S$ opposite $u$ lies in $\partial K$}.
\end{equation}
The boundary here is that of $K$, not that of a single product cell.
\subsection*{Fiber type}
If $M=\varnothing$, that is,
the corresponding contraction is of fiber type,
then $\lambda_u\geq 0$ for all $u\in S$, so the last two
identities in \eqref{eq:lift}
give $o_K\in S$.
Since $o_K$ is a vertex
of $\cT$, it is a vertex of $S$.
By uniqueness of barycentric coordinates,
$\lambda_{o_K}=1$ and all other coefficients vanish.
Thus the first
identity in \eqref{eq:lift} reduces to $a+\widehat{o_K}=0$.
If this relation is contractible, then every maximal cone
of $\Sigma$
must contain either $a$ or $\widehat{o_K}$ by
Corollary~\ref{cor:maximal}.
However, some maximal cones contain neither ray.
For example, take
an upper maximal cone arising from a type~7 base simplex.
It does not
contain $a$, and since the base simplex
does not have $o$ as a vertex,
it does not contain $\widehat{o_K}$ either.
This excludes fiber type.

\section[The four remaining staircase cases]{The four remaining staircase cases}\label{sec:screen}

With the fiber-type case excluded, we now use
\eqref{eq:boundary} to narrow down the staircases that could come
from a birational contraction. In this case at least one weight
in \eqref{eq:lift} is negative. In types~1--6 the first vertex of the
base simplex is $o$ and the first vertex of the small triangle is
$z_0$. Thus the start of every staircase is $o_K$, and all other
weights are zero. Therefore, only types~7--9 require consideration.
The affine barycentric coordinates of $o$ for each of the
two representatives $(i,j)=(0,0),(1,1)$, and the four partial sums
used for the $H$ steps, are
\begin{center}
\small
\setlength{\tabcolsep}{4pt}
\begin{tabular}{ccll}
\toprule
Type & $(i,j)$ & $(c_0,\ldots,c_4)$ & $(C_0,C_1,C_2,C_3)$\\
\midrule
7 & $(0,0)$ & $(0,-5/2,3,-1,3/2)$ & $(0,-5/2,1/2,-1/2)$\\
7 & $(1,1)$ & $(0,-7/2,4,-3/2,2)$ & $(0,-7/2,1/2,-1)$\\
8 & $(0,0)$ & $(-5/2,3,-1,3/2,0)$ & $(-5/2,1/2,-1/2,1)$\\
8 & $(1,1)$ & $(-7/2,4,-3/2,2,0)$ & $(-7/2,1/2,-1,1)$\\
9 & $(0,0)$ & $(-5/2,3,3/2,1,-2)$ & $(-5/2,1/2,2,3)$\\
9 & $(1,1)$ & $(-7/2,4,2,3/2,-3)$ & $(-7/2,1/2,5/2,4)$\\
\bottomrule
\end{tabular}
\end{center}
\subsection*{Types 7 and 8}
For clarity, the type~7 coordinate lists are
\begin{align*}
(0,0):\quad&
 (0,0,6,0),\ (0,6,6,0),\ (2,5,5,2),\
 (6,0,6,0),\ (0,0,4,-4),\\
(1,1):\quad&
 (0,0,4,-4),\ (4,4,4,-4),\ (5,2,5,-2),\
 (4,-4,4,-4),\ (0,0,0,-6).
\end{align*}
Substitution verifies that the listed coefficients have weighted sum
$o$ and sum to $1$. The type~8 order deletes the first vertex of
type~7, which has coefficient zero, retains the other four in order,
and appends $s_{ij}$ with coefficient zero.

The row sums are $(d_0,d_1,d_2)=(1,0,0)$,
so their partial sums are
$(D_0,D_1,D_2)=(1,1,1)$.
Thus both $V$ steps record the value $1$.
In particular, at an $HV$ corner following the $k$th horizontal step
the coefficient is $1-C_{k-1}$ by Lemma~\ref{lem:prefix}.
By Lemma~\ref{lem:corners}, deleting this corner leaves an
interior facet. If the coefficient is positive, this violates
\eqref{eq:boundary}.

In type~7 all four partial sums are less than $1$, so a $V$ cannot
immediately follow an $H$. Only $VVHHHH$ is left. In type~8 the first
three partial sums are less than $1$, while the fourth is $1$.
A vertical run can therefore start only before the first $H$ or
after the last one. This leaves $VVHHHH$, $VHHHHV$, and $HHHHVV$.
These are necessary restrictions; we do not need the converse
that the remaining paths pass all boundary tests.

\subsection*{Type 9}
In the type~9 order the coefficient of the fourth vertex,
$B_3=t_{i,j+1}$, is $1$ for $(0,0)$ and $3/2$ for $(1,1)$.
Here $B_3=(4,4,4,-4)$ and $(6,0,0,-6)$ respectively.

The total in column~3 is therefore positive, so every staircase
has a positive node in that column. Delete one such node. The
start $(B_0,z_0)$ survives, so the second projection of the
remaining face contains an interior point $z_0$ of $\Delta$.
Since deleting one node in column 3 leaves all other columns
$0,1,2,4$ nonempty,
its first projection contains the tetrahedron on all the base
vertices except $B_3$. This is an internal facet of the base
triangulation, since replacing $t_{i,j+1}$ by $t_{i+1,j}$
gives the neighboring type~8 simplex. Neither projection of the
remaining face lies in a facet of its factor. Since every facet of
$Q_4\times\Delta$ comes from one of the factors, the remaining
face is not a boundary face. This violates \eqref{eq:boundary}
for every type~9 staircase, without inspecting their step words.

\section{The final cone extension tests}\label{sec:final}

Section~\ref{sec:screen} leaves four combinations of base type
and staircase path:
$VVHHHH$ for type~7, and $HHHHVV$, $VVHHHH$, and $VHHHHV$
for type~8.
As we will see below, for each fixed $(i,j)$, the last two
paths of type~8 give the same wall relation up to a cyclic
permutation of $z_1,z_2,z_3$.
Thus we have only three cases to consider, listed as
Cases~I--III in the table below.

For a fixed $(i,j)$, the type~7 base order is
\[
(b_0,b_1,b_2,b_3,b_4)=(v_j,t_{i-1,j},s_{i-1,j-1},t_{i+1,j},v_{j+1}),
\]
and the corresponding type~8 order is $(b_1,b_2,b_3,b_4,s_{ij})$.
Write $b_{k\ell}=\widehat{(b_k,z_\ell)}$.
The subscript $\ell$ refers to
the actual point $z_\ell$,
not the row number in a chosen small triangle.

Consider the staircase $VVHHHH$ of type~7 in $(z_0,z_1,z_2)$.
For $(i,j)=(0,0)$, the barycentric coordinates of $o_K$
in this simplex, in path order, are
\[ (1,0,-1,-5/2,3,-1,3/2) \]
by Lemma~\ref{lem:prefix}.
Thus
\[
 a+b_{00}+3b_{22}+\tfrac32 b_{42}
       =b_{02}+\tfrac52 b_{12}+b_{32}.
\]
The coefficient of $b_{01}$ is zero.
This is the relation associated with the wall obtained by
omitting $b_{00}$ from the ray set of the upper maximal cone.

We next consider the three remaining staircases of type~8 for
$(i,j)=(0,0)$. By Lemma~\ref{lem:prefix}, we obtain the following
barycentric coordinates of $o_K$, listed in path order.

For $HHHHVV$ in the product with $(z_0,z_1,z_2)$, the coordinates are
\[
  (-5/2,3,-1,3/2,0,0,0).
\]
Substitution into \eqref{eq:lift} gives
\[
  a+3b_{20}+\tfrac32 b_{40}=\tfrac52 b_{10}+b_{30}.
\]

For $VVHHHH$ in the product with $(z_0,z_1,z_2)$, the coordinates are
\[
  (1,0,-7/2,3,-1,3/2,0).
\]
The resulting relation is
\[
  a+b_{10}+3b_{22}+\tfrac32 b_{42}=\tfrac72 b_{12}+b_{32}.
\]

For $VHHHHV$ we use the triangle $(z_0,z_2,z_3)$
so that the horizontal
steps lie in the $z_2$ row, as in the preceding case.
The coordinates are
\[
  (1,-7/2,3,-1,3/2,0,0).
\]
Their nonzero coordinates agree at the same product
vertices, so they give the same relation.
The following table summarizes the negative and positive
supports of the wall relations in the three cases.
Since $a\in P$ in every case, we omit $a$ from the last column.
\begin{center}
\begin{tabular}{clll}
\toprule
Case & Original type and path & $M$ & $P\setminus\{a\}$\\
\midrule
I & $7:\ VVHHHH$ & $b_{02},b_{12},b_{32}$ & $b_{00},b_{22},b_{42}$\\
II & $8:\ HHHHVV$ & $b_{10},b_{30}$ & $b_{20},b_{40}$\\
III & $8:\ VVHHHH$ or $VHHHHV$ & $b_{12},b_{32}$ & $b_{10},b_{22},b_{42}$\\
\bottomrule
\end{tabular}
\end{center}
The support table is the same at $(1,1)$: the numerical weights are
different, but their signs, including the zeros, are unchanged.
Every cyclic variant is equivalent by the symmetry of the outer
triangle.

We now rule out the three cases using Corollary~\ref{cor:maximal}.
\begin{enumerate}
\item[(i)] Consider Cases I and III. Let $\sigma$ be the maximal cone
corresponding to the type~7 staircase $VHHHVH$ in the product with
$(z_0,z_2,z_3)$. Its rays are generated by
\[
  b_{00},\ b_{02},\ b_{12},\ b_{22},\ b_{32},\ b_{33},\ b_{43}.
\]
In both cases, $\sigma$ contains all the rays in $M$ but contains
neither $a$ nor $b_{42}$, both of which belong to $P$. Thus
$\sigma$ misses at least two rays of $P$, contrary to
Corollary~\ref{cor:maximal}.
\item[(ii)] Consider Case II. Let $\sigma$ be the maximal cone
corresponding to the type~7 staircase $HHHVHV$ in the product with
$(z_0,z_1,z_2)$. Its rays are generated by
\[
  b_{00},\ b_{10},\ b_{20},\ b_{30},\ b_{31},\ b_{41},\ b_{42}.
\]
The cone $\sigma$ contains both rays in $M$, namely $b_{10}$
and $b_{30}$, but contains neither $a$ nor $b_{40}$, both of
which belong to $P$. This again contradicts
Corollary~\ref{cor:maximal}.
\end{enumerate}
This excludes every remaining birational candidate.
Together with the fiber-type argument in Section~\ref{sec:reduce},
it proves the first assertion of Theorem~\ref{thm:main}.

If a nontrivial projective toric contraction started at $X_\Sigma$,
its relative cone of curves would have an extremal ray, whose
contraction would give an elementary contraction starting at
$X_\Sigma$ \cite[Theorems~4.1 and 4.5]{FujinoSatoMori}. This proves
the last assertion of Theorem~\ref{thm:main}. In particular $X_\Sigma$
itself is not projective.

\begin{proof}[Proof of Corollary~\ref{cor:higher-dimensional-counterexamples}]
Let $X=X_\Sigma$ be the sevenfold in Theorem~\ref{thm:main}, and put
$Z=X\times\mathbb P^m$, where $m=d-7$.
Then $Z$ is complete and $\Q$-factorial.
It is nonprojective, since $X$ is nonprojective and is isomorphic
to a closed subvariety of $Z$.
The case $m=0$ follows from Theorem~\ref{thm:main}, so assume $m\geq 1$.

Let $\Delta$ be the fan of $\mathbb P^m$, with primitive ray
generators $u_0,\ldots,u_m$.
The primitive collections of $\Sigma\times\Delta$ are precisely
the primitive collections of $\Sigma$, viewed in the first factor,
together with $\{u_0,\ldots,u_m\}$ in the second factor.
The additional primitive relation is
\[
u_0+\cdots+u_m=0.
\]
Every wall relation of $\Sigma\times\Delta$ comes from a wall
relation of one factor, with zero coefficients on the rays of the
other factor. Since cones of the product fan are exactly products
of cones, the cone extension condition in
Proposition~\ref{prop:criterion} holds for such a relation if and
only if it holds in the corresponding factor.
Thus a contractible relation coming from $\Sigma$ would give an
elementary contraction of $X$, contrary to Theorem~\ref{thm:main}.
The relation $u_0+\cdots+u_m=0$ gives the fiber-type contraction
$Z\to X$. Hence $Z$ has no elementary birational contraction.

Every flip, flop, or anti-flip in the sense of
\cite[Definition~2.2]{FujinoSatoProjectivity} requires a small
projective toric contraction of relative Picard number one.
Therefore, no such operation can start from $Z$, and $Z$ cannot
be made projective by any finite sequence of these operations.
\end{proof}

\begin{remark}
Theorem~\ref{thm:main} does not exclude proper birational
contractions of relative Picard number greater than one.
For example, let $\Sigma_0$ be the fan over the proper faces
of the pyramid. Since $\Sigma$ refines $\Sigma_0$, we obtain
a proper birational toric morphism
$X_\Sigma\to X_{\Sigma_0}$.
The target is projective, since $\Sigma_0$ is the normal fan
of the polar polytope. The morphism itself is nonprojective
and has relative Picard number greater than one.
\end{remark}

\begin{remark}[Independent computational verification]
The fan in Theorem~\ref{thm:main} can also be checked using the code
in \cite{FujinoSatoSevenfoldCode}. The code reconstructs the fan from
the data in Section~4 and checks every wall relation against the cone
extension criterion using exact integer arithmetic. This computation
is not used in the proof.
\end{remark}

\appendix
\section{Algebraicity of complex analytic contractions of complete toric varieties}
\label{app:algebraicity}

We first recall the algebraic statement.

\begin{theorem}\label{thm-tanaka}
Let $f\colon X\to Y$ be a contraction morphism of normal varieties defined over an algebraically closed field $k$.
Assume that $X$ is toric.
Then $Y$ becomes a toric variety such that $f\colon X\to Y$ is a toric morphism.
\end{theorem}

For the proof of Theorem \ref{thm-tanaka}, see, for example,
\cite[Proposition 2.7]{tanaka}.
We now prove the analytic counterpart. An analytic contraction is a
proper surjective holomorphic map $f\colon X'\to Y$ of normal complex
spaces with $f_*\OO_{X'}=\OO_Y$.
In this paper, we call $f$ \emph{elementary} if $\rho(X'/Y)=1$, where
numerical equivalence of line bundles over $Y$ is tested on
the compact irreducible curves contracted by $f$.

\begin{theorem}\label{thm-algebraic}
Let $X$ be a complete toric variety defined over $\mathbb C$ and
let $f\colon X^{\mathrm{an}}\to Y$ be a contraction morphism between normal complex analytic spaces,
where $X^{\mathrm{an}}$ denotes the analytification of $X$.
Then $Y$ becomes a complete toric variety and
$f$ is the analytification of a toric morphism.
\end{theorem}

Although Theorem \ref{thm-algebraic} may be known to the experts,
the authors could not find it in the standard literature.
Hence we give a detailed proof based on \cite[Theorem~1]{hausen} for the
reader's convenience.
For the proper GAGA results used below, see
\cite[Exp.~XII, 3.2 and 4.2--4.5]{SGA1}.

\begin{proof}[Proof of Theorem \ref{thm-algebraic}]
By proper GAGA and Theorem~\ref{thm-tanaka}, it suffices to show that
$Y$ is the analytification of an algebraic variety.
To algebraize $Y$, we may replace $X$ by a smooth projective toric
variety $\widetilde X$ with a proper birational toric morphism
$\pi\colon\widetilde X\to X$, obtained by toric Chow's lemma
(see, for example, \cite[Proposition 2.17]{oda}) and
toric resolution of singularities
(see, for example, \cite[Theorem 11.1.9]{CLS11}).
Indeed, by normality of $X$
and proper GAGA, we have
$(\pi^{\mathrm{an}})_*\mathcal O_{\widetilde X^{\mathrm{an}}}
  =\mathcal O_{X^{\mathrm{an}}}$.
Hence $f\circ\pi^{\mathrm{an}}$ is again a contraction. For the
argument below, we continue to write $X$ and $f$ for the smooth
projective model and the resulting contraction, respectively.

We first descend the torus action to $Y$.
Let $\mu_X\colon T\times X\to X$ denote the action of the dense torus $T$ of $X$.
Since $f_*\mathcal O_X=\mathcal O_Y$, the fibers
of $f$ are connected by Stein factorization.
By Blanchard's lemma in the form of
\cite[Theorem~5.2.1]{wi}
(see also \cite[Proposition~I.1]{bla}),
the action descends to a unique holomorphic action $\mu_Y\colon T\times Y\to Y$ such that $f\circ \mu_X=\mu_Y\circ (\mathrm{id}_T\times f)$.

We next identify an open dense orbit in $Y$. Note that $Y$ is compact and irreducible since $X$ is compact and irreducible and $f$ is surjective. We set $x_0 := 1_T \in T \subset X$, $y_0 := f(x_0) \in Y$, and $O := T \cdot y_0 = f(T)$. Since $T$ is dense in $X$ and $f$ is continuous and surjective, $O$ is dense in $Y$. Because the singular locus $Y_{\mathrm{sing}}$ of $Y$ is a proper closed $T$-invariant analytic subset of $Y$, we must have $O \subset Y_{\mathrm{sm}}$,
where $Y_{\mathrm{sm}}$ is the smooth locus of $Y$.

Let $U := f^{-1}(Y_{\mathrm{sm}}) = X \setminus f^{-1}(Y_{\mathrm{sing}})$. Since $X$ is a connected complex manifold and $f^{-1}(Y_{\mathrm{sing}})$ is a proper closed analytic subset of $X$, $U$ is a connected complex manifold containing $T$, and $f|_U \colon U \to Y_{\mathrm{sm}}$ is a proper surjective holomorphic map between complex manifolds.
By Sard's theorem, the surjection $f|_U$ has a point where its differential is surjective. The set of such points is open in $U$
and therefore meets the dense subset $T$.
Hence, by $T$-equivariance, $f|_T \colon T \to Y_{\mathrm{sm}}$ is a holomorphic submersion everywhere. In particular, its image $O = T \cdot y_0$ is an open and dense subset of $Y$.

We now show that the isotropy group
$H:=\{t\in T\,|\, t\cdot y_0=y_0\}$
is connected. Because $f|_T \colon T \to O$ is a holomorphic submersion, there exist an open neighborhood $U_0 \subset O$ of $y_0$ and a holomorphic section $s \colon U_0 \to T$ of $f|_T$ with $s(y_0) = 1_T$. For every point $x \in F_{y_0} = f^{-1}(y_0)$, the holomorphic map $\sigma_x \colon U_0 \to X$ defined by $\sigma_x(u) := s(u) \cdot x$ satisfies
\[
(f \circ \sigma_x)(u) = s(u) \cdot f(x) = s(u) \cdot y_0 = u \qquad (u \in U_0).
\]
Differentiating at $y_0$ gives $df_x \circ d(\sigma_x)_{y_0} = \mathrm{id}_{T_{y_0} O}$, so $df_x \colon T_x X \to T_{y_0} O$ is surjective for every $x \in F_{y_0}$. By the implicit function theorem, $F_{y_0}$ is a smooth complex submanifold of $X$. Since $F_{y_0}$ is connected, it is a connected complex manifold. Observing that
\[
H = F_{y_0} \cap T = F_{y_0} \setminus \bigl(F_{y_0} \cap (X \setminus T)\bigr)
\]
is the complement of a proper closed analytic subset (as $1_T \in F_{y_0} \cap T$) in the connected complex manifold $F_{y_0}$,
we conclude that $H$ is connected.

To apply Hausen's criterion, it remains to examine the
orbit closures in $Y$. Since $X$ is a complete toric variety, $X$ has finitely many $T$-fixed points $x_1, \dots, x_r \in X$ such that for every $x \in X$, the orbit closure $\overline{T \cdot x}$ contains at least one $x_i$. We set $y_i := f(x_i) \in Y$ for $i = 1, \dots, r$. By $T$-equivariance, each $y_i$ is fixed by $T$.
Therefore, its isotropy group $\operatorname{Stab}_T(y_i)=T$ is reductive. Moreover, for any $y \in Y$, choosing $x \in X$ with $f(x) = y$ and $i \in \{1, \dots, r\}$ with $x_i \in \overline{T \cdot x}$, continuity and $T$-equivariance of $f$ yield
\[
y_i = f(x_i) \in f(\overline{T \cdot x}) \subset \overline{f(T \cdot x)} = \overline{T \cdot y}.
\]

We have verified all hypotheses of Hausen's algebraicity criterion \cite[Theorem~1]{hausen} for the connected reductive complex Lie group $T$ acting on the normal complex analytic space $Y$. We note that the orbit $T \cdot y_0$ is open and dense in $Y$, the isotropy group $H$
is connected, the points $y_1, \dots, y_r$ have reductive isotropy groups, and every $T$-orbit closure in $Y$ contains some $y_i$. Therefore, by \cite[Theorem 1]{hausen}, $Y$ is the analytification of a normal complex algebraic variety.
We now return to the original $X$ and $f$. The algebraic
model of $Y$ is proper because $Y$ is compact. Proper GAGA algebraizes
$f$ and identifies the analytification of the algebraic direct image
of the structure sheaf with $f_*\OO_{X^{\mathrm{an}}}=\OO_Y$.
Thus the resulting algebraic morphism is a contraction.
The assertion now follows from Theorem~\ref{thm-tanaka}.
\end{proof}

\begin{proof}[Proof of Corollary~\ref{cor:analytic}]
Since $X$ is a nonprojective complete $\Q$-factorial toric variety over
$\mathbb{C}$, its analytification $X^{\mathrm{an}}$ is a nonprojective
compact normal Moishezon space with kawamata log terminal (hence
rational) singularities, so it is not K\"ahler by
\cite[Theorem~1.6]{namikawa}. By Theorem~\ref{thm-algebraic}, every
analytic contraction from $X^{\mathrm{an}}$ to a normal complex
analytic space is the analytification of a toric contraction. Proper
GAGA identifies line bundles and contracted compact irreducible curves
with their algebraic counterparts, preserving their degrees. Thus
analytification preserves the relative Picard number, and
Theorem~\ref{thm:main} implies that $X^{\mathrm{an}}$ admits no
analytic elementary contraction.
\end{proof}

\bibliographystyle{amsalpha}
\bibliography{ref}
\end{document}